\documentclass[reqno, 11pt]{article}

\usepackage{amsmath}
\usepackage{amsfonts}
\usepackage{amsthm}
\usepackage{amssymb,mathtools}
\usepackage{array,enumitem,microtype}
\usepackage[colorlinks=true,linkcolor=blue,citecolor=red,urlcolor=blue]{hyperref}
\usepackage[margin=1in]{geometry}
\usepackage[T1]{fontenc}
\usepackage{lmodern}
\usepackage{aliascnt}
\usepackage[nameinlink,noabbrev,capitalize]{cleveref}
\usepackage[sort,compress,numbers]{natbib}
\usepackage[utf8]{inputenc}
\usepackage{xcolor}
\usepackage{needspace}
\numberwithin{equation}{section}

\setlist[enumerate]{label=\textup{(\roman*)},leftmargin=*}
\newtheorem{theorem}{Theorem}[section]
\newaliascnt{proposition}{theorem}
\newtheorem{proposition}[proposition]{Proposition}
\aliascntresetthe{proposition}
\crefname{proposition}{Proposition}{Propositions}
\newaliascnt{lemma}{theorem}
\newtheorem{lemma}[lemma]{Lemma}
\aliascntresetthe{lemma}
\crefname{lemma}{Lemma}{Lemmas}
\theoremstyle{definition}
\newaliascnt{problem}{theorem}
\newtheorem{problem}[problem]{Problem}
\aliascntresetthe{problem}
\crefname{problem}{Problem}{Problems}
\newaliascnt{definition}{theorem}

\aliascntresetthe{definition}
\crefname{definition}{Definition}{Definitions}
\newaliascnt{remark}{theorem}

\aliascntresetthe{remark}
\crefname{remark}{Remark}{Remarks}
\newaliascnt{example}{theorem}

\aliascntresetthe{example}
\crefname{example}{Example}{Examples}
\newaliascnt{conjecture}{theorem}

\aliascntresetthe{conjecture}
\crefname{conjecture}{Conjecture}{Conjectures}
\allowdisplaybreaks[4]

\newcommand{\ind}[1]{\mathbf{1}_{\{#1\}}}

\title{A solution to Kotzig's problem on tournaments}

\author{Yulai Ma$^{\color{blue} \dag}$, Jiaxiang Yang$^{\color{blue} \ddag}$\thanks{Corresponding author}
\\[2mm]
{\small $^{\color{blue}\dag \ddag}$ Center for Combinatorics, LPMC,}\\[-0.8ex]
{\small Nankai University, Tianjin 300071, P.R.~China}\\
{\small {\color{blue} $^\dag$} Email address: ylma@nankai.edu.cn}\\
{\small {\color{blue} $^\ddag$} Email address: yjxmath@163.com}\\
}

\date{\today}

\begin{document}

\maketitle

\begin{abstract}
A tournament is an orientation of a complete graph. A tournament
is Kotzig if deleting any one vertex produces the same isomorphism
type. We prove that a nonempty finite tournament is Kotzig if and
only if it is obtained by replacing every vertex of a vertex-transitive
tournament by a copy of the same transitive tournament or by a copy
of the same tournament obtained by deleting one vertex from an
arc-transitive tournament on at least three vertices.
Our result solves a problem posed by Kotzig in 1973 and recorded
by Bondy and Murty [Graph Theory with Applications (1976),
Problem 45, p.~252].
\end{abstract}

\noindent
\begin{small}
\emph{2020 Mathematics subject classification}:  05C20, 05C60, 05C75.
\end{small}

\noindent
\begin{small}
\emph{Keywords}: Tournament; Kotzig tournament; Vertex-deleted subtournament;
Vertex-transitivity; Arc-transitivity.
\end{small}

\section{Introduction}
All tournaments considered here are finite. A tournament $T$
consists of a set $V(T)$ of points, called vertices, with exactly one
arrow between each pair of different points. Write $x\to y$, or say
that $x$ beats $y$, when the arrow points from $x$ to $y$. This arrow
is an \emph{arc}, with tail $x$ and head $y$. There is no arrow from a
point to itself. Removing $u$ and every arrow involving it leaves a
tournament $T-u$, called a card; the removed vertex is its root.
An isomorphism $\phi:T\to T'$ matches the vertices one to one,
using every vertex of $T'$ exactly once; such a matching is called
a bijection. It also satisfies
$x\to y$ in $T$ if and only if $\phi(x)\to\phi(y)$ in $T'$.
Thus only the names of the points change. Write $T\cong T'$ when
such a matching exists. Matched points beat the same number of
vertices, since the matching pairs their beaten vertices as well.
An automorphism is an isomorphism from
a tournament to itself.

A nonempty tournament is Kotzig if
all its cards are isomorphic. Kotzig's characterization problem was
recorded by Bondy and Murty~\cite{BM}.
Lin, Huang and Li~\cite{LHL} later characterized the possible outdegree
vectors of Kotzig tournaments.
The same-outdegree extension property used below also follows from the
extension argument in El-Issawi~\cite{EI} and a count
of automorphisms. We retain a direct proof because it also recognizes
intact outdegree classes when the deleted roots have different outdegrees.

A tournament is vertex-transitive if, for any two vertices,
some automorphism sends the first to the second. It is
arc-transitive if, for any arcs $a\to b$ and $c\to d$, some
automorphism sends $a$ to $c$ and $b$ to $d$ simultaneously.
The map may depend on the vertices or arcs chosen.
The transitive tournament $Tr_\ell$ has an ordering of its
$\ell$ vertices in which every arrow points forward. In the lexicographic product $R[K]$, replace each vertex $p$
of $R$ by a tournament $K_p$ isomorphic to $K$, where the
tournaments $K_p$ have pairwise disjoint vertex sets. Each
$K_p$ is called a copy of $K$. Keep the arcs within each
copy. If $p\to q$ in $R$, direct every arc between $K_p$
and $K_q$ from $K_p$ to $K_q$.
For a set $X$ of vertices of $T$, the induced tournament $T[X]$ keeps the vertices in $X$ and all arrows between them.

For sets of vertices, $x\in A$ means that $x$ belongs to $A$, and
$|A|$ is their number.    A nonempty set $B$ is a module if every outside vertex
beats all of $B$ or loses to all of $B$. A partition into modules
divides all vertices into disjoint nonempty sets of this kind:
every vertex belongs to exactly one part. The quotient has
one vertex for each part, with the common direction between parts.

\begin{problem}[\cite{BM}]
Characterize all nonempty finite tournaments $T$ such that
\[
T-u\cong T-v
\]
whenever $u$ and $v$ are vertices of $T$.
\end{problem}
Jean~\cite{Jean} and Pouzet~\cite{Pouzet} characterized
tournaments on at least five vertices whose two-vertex
deletions are all isomorphic. Such tournaments are either
transitive or arc-transitive. Arc-transitive tournaments
were characterized independently by Kantor~\cite{Kantor}
and Berggren~\cite{Berggren}. The characterization of $(n-1)$-monomorphic tournaments
of order $n$, that is, Kotzig tournaments, was described
as an open problem by Boushabi and Boussa\"{\i}ri
\cite{BB2012} in 2012, by Attas, Boussa\"{\i}ri and
Souktani~\cite{ABS2026} in the 2021 preprint of their
2026 paper, and by Boussa\"{\i}ri, Souktani, Talbaoui
and Zouagui~\cite{BSTZ} in 2022.
The following theorem gives a complete solution to
this problem.
\Needspace{11\baselineskip}
\begin{theorem}\label{thm:main}
A nonempty finite tournament is Kotzig if and only if it has one of the following forms:
\begin{enumerate}
\item $R[Tr_\ell]$, where $R$ is vertex-transitive and $\ell\ge1$;
\item $R[P-w]$, where $R$ is vertex-transitive, $P$ is an arc-transitive tournament with at least three vertices, and $w\in V(P)$.
\end{enumerate}
The one-vertex tournament is permitted as $R$, and the two families may overlap.
\end{theorem}

It was conjectured that the first family alone would suffice.
El-Issawi~\cite{EI} attributes this conjecture
to Kotzig and reports counterexamples of arbitrarily large
order. Abdel-Jalil~\cite{AJ} attributes it
to Fra\"iss\'e and gives a six-vertex counterexample and
a family of counterexamples obtained by lexicographic
products.

Here we prove that every nonempty finite Kotzig tournament
outside the first family belongs to the second family.
The remainder of this paper is organized as follows.
In Section~\ref{sec:module}, we establish some preliminary results and
construct blocks using adjacent outdegree classes.
In Section~\ref{sec:classification}, we prove that these
blocks are modules and complete the proof of the main theorem.

\section{Preliminaries}\label{sec:module}
The outdegree $d^{+}_T(x)$ is the number of vertices beaten by $x$ in $T$. An
outdegree class consists of all vertices with one specified outdegree. Write
$N^+(x)$ and $N^-(x)$ for the vertices beaten by $x$ and beating $x$,
respectively. These are sets; their sizes are the outdegree
and indegree of $x$. In particular, $d^{+}_T(x)=|N_T^+(x)|$.
The two sets partition all points other than $x$, so their sizes
sum to $|V(T)|-1$. A subscript specifies which tournament supplies
the arrows; for example, $N^+_{T-u}(x)$ is taken after deleting $u$.
A tournament is regular if all its outdegrees are equal. Our indicator notation $\ind{\text{condition}}$ is $1$ when the
condition holds and $0$ otherwise. For example, $\ind{x=u}$ is
$1$ just at the point $x=u$.

\begin{proposition}[{\cite{MP}}]\label{prop:mp-outdegrees}
Let $X$ be a nonempty tournament. Suppose that for every nonnegative
integer $r$, the number of vertices of outdegree $r$ in the card $X-u$
is independent of the choice of $u\in V(X)$. Then all nonempty outdegree classes of $X$
have the same size $m$. Each vertex beats $(m-1)/2$ vertices in
its own class and in each higher class. It loses to $(m-1)/2$
vertices in its own class and in each lower class.
\end{proposition}

Let $T$ be a Kotzig tournament with outdegree classes
$V_0,\ldots,V_{\ell-1}$ in increasing order.
By Proposition~\ref{prop:mp-outdegrees}, every outdegree class has
the same size $m$. Put $h=(m-1)/2$.

Each vertex beats $h$ vertices in its own class and in each
higher class, and $m-h=h+1$ vertices in each lower class.
Therefore, for every $x\in V_i$,
$
d_T^+(x)=i(h+1)+(\ell-i)h=\ell h+i.
$
In particular, the outdegrees of any two consecutive outdegree classes
differ by exactly one.

\begin{lemma}\label{lem:extension}
Let $T$ be a Kotzig tournament, and let $u,v$ be two vertices of $T$.
Given a card isomorphism $\phi\colon T-u\to T-v$, the following hold.

\begin{enumerate}
\item[(1)] If an outdegree class of $T$ has an outdegree higher than both
those of $u$ and $v$, or lower than both, then $\phi$ maps this
class in the first card onto the same class in the second card.

\item[(2)] If $u$ and $v$ have the same outdegree, then extending
$\phi$ by $u\mapsto v$ gives an automorphism of $T$.

\item[(3)] For any two vertices in the same outdegree class of $T$,
there exists an automorphism of $T$ that maps the first vertex
to the second.
\end{enumerate}
\end{lemma}
\begin{proof}
 (1) Suppose first that some outdegree class is higher than
the classes containing both roots. Let $V_k$ be the highest
outdegree class of the original tournament. Starting from $V_k$,
proceed downwards.
Let $m$ be the size of each outdegree class and put $h=(m-1)/2$.
Since neither root belongs to $V_k$, all $m$ vertices of this
class remain.

By Proposition~\ref{prop:mp-outdegrees}, every remaining vertex has exactly $h$ wins
against $V_k$ in the original tournament.
Since the deleted vertices lie outside $V_k$, none of these wins
is lost.
As $\phi$ preserves arcs, every remaining vertex in the second
card also has exactly $h$ wins against $\phi(V_k)$.

Now consider only the second card.
Both $V_k$ and $\phi(V_k)$ contain $m$ vertices, and every
remaining vertex has the same number of wins against these
two sets.
For each remaining vertex $x$ in the second card, define
$
p(x)=\mathbf{1}_{\{x\in V_k\}}
-\mathbf{1}_{\{x\in\phi(V_k)\}}.
$

Since the two sets have the same size, the total weight of $p$
is zero.
Since every remaining vertex has the same number of wins
against these two sets, for every remaining vertex $x$, we have
$
\sum_y p(y)=0,
\sum_{x\to y}p(y)=0.
$

In a tournament, there is exactly one arc between any two
distinct vertices.
Expanding the square, we obtain
$
0
=\left(\sum_x p(x)\right)^2=\sum_x p(x)^2
+2\sum_x p(x)\sum_{x\to y}p(y)=\sum_x p(x)^2.
$

Therefore, $p(x)=0$ for every remaining vertex $x$, that is,
$x\in V_k$ if and only if $x\in\phi(V_k)$.
Hence $\phi(V_k)=V_k$.
Remove this class from both cards simultaneously. The restriction
of $\phi$ is still an isomorphism between the remaining
induced tournaments. If the next highest outdegree class is
still higher than both roots, Proposition~\ref{prop:mp-outdegrees}
applied in the original tournament shows that every remaining
vertex has exactly $h$ wins against this class. Removing
the already identified classes does not change any of these
wins. Thus the same argument applies to this next class.
Repeat until the class containing the root of higher outdegree
is reached. If no class is higher than both roots, this
downward identification is vacuous.

Start again with the original tournament and the two original
cards, and reverse all arcs simultaneously.
The reversed tournament is still Kotzig, since arc reversal
commutes with vertex deletion, and an isomorphism still
preserves arcs after both tournaments are reversed.
The outdegree of each vertex becomes $|V(T)|-1$ minus its original
outdegree, so the original lowest outdegree class becomes
the highest outdegree class.
Thus the above identification process can be applied to the
reversed tournament, identifying the classes successively
upwards from the original lowest class until the class
containing the root of lower outdegree is reached.

(2) Suppose that $u$ and $v$ have the same outdegree.
By (1), $\phi$ maps every outdegree class other than
the common outdegree class containing $u$ and $v$
onto itself. Since $\phi$ is a bijection, it also maps
the remaining vertices of their common outdegree
class in $T-u$ onto those in $T-v$.

Thus every pair of vertices matched by $\phi$ has the
same outdegree in the original tournament and the same
outdegree in their respective cards.

For each surviving vertex, the difference between its
outdegree in the original tournament and its outdegree
in the card is the number of wins lost by deleting the root.
A difference of $1$ means that the vertex originally beats
the root, while a difference of $0$ means that it originally
loses to the root.
Since the corresponding vertices have the same outdegree
in the original tournament and the same outdegree in their
respective cards, these two differences are equal. Thus,
$
d^{+}_T(x)-d^{+}_{T-u}(x)
=d_T^+(\phi(x))-d_{T-v}^+(\phi(x)).
$

Hence $x\to u$ if and only if $\phi(x)\to v$.
The arcs between the surviving vertices are already preserved
by $\phi$, and all the arcs incident with the roots have now
also been verified.

(3) In a Kotzig tournament, any two roots with the same
outdegree have isomorphic cards.
Applying (2) to these two cards gives an automorphism
that maps the first root to the second.
This is precisely the transitivity on each outdegree class
stated in the last part of the lemma.
\end{proof}

A module $M$ of a tournament $T$ is called transitive if
$T[M]$ is a transitive tournament.

\begin{lemma}[{\cite{BBS}}]\label{lem:transitive-module-union}
Let $T$ be a tournament and let $M,N$ be transitive modules
of $T$. If $M\cap N\ne\varnothing$, then $M\cup N$ is
a transitive module of $T$.
\end{lemma}

\begin{lemma}[\cite{Jean,Pouzet,BSTZ}]
\label{lem:jean-pouzet}
Let $P$ be a non-transitive tournament on at least five vertices.
If all tournaments obtained from $P$ by deleting two vertices
are isomorphic, then $P$ is arc-transitive.
\end{lemma}

\begin{lemma}[\cite{BK2026}]\label{lem:kotzig-product}
Let $R$ be a nonempty vertex-transitive tournament and let $K$
be a Kotzig tournament. Then their lexicographic product $R[K]$
is a Kotzig tournament.
\end{lemma}

Fix two adjacent outdegree classes $L=V_i$ and $H=V_{i+1}$ of $T$.
Call them low and high and put $D=L\cup H$. By the outdegree calculation
after Proposition~\ref{prop:mp-outdegrees}, their outdegrees are
$d=\ell h+i$ and $d+1$, respectively.

\begin{lemma}\label{lem:root-attachments}
Let $T$ be a Kotzig tournament. Fix two consecutive outdegree classes
$L,H$, with $L$ having the lower outdegree. Put $D=L\cup H$,
take $u\in D$, and fix the labelled card $T-u$. An attachment of $u$ assigns a direction to the arc between $u$
and each surviving vertex. An attachment is called admissible
if the resulting tournament is isomorphic to $T$.
The prescribed outdegree is one of the outdegrees of the two selected
classes.

\begin{enumerate}
\item[(1)] For any vertex $v$ of the prescribed outdegree and any card
isomorphism $\phi\colon T-u\to T-v$, there exists an admissible
attachment such that extending $\phi$ by $u\mapsto v$ gives
an isomorphism from the resulting tournament to $T$.

\item[(2)] For each prescribed outdegree, there is exactly one
admissible attachment in which the root $u$ has that outdegree.

\item[(3)] The two admissible attachments agree on the direction
of every arc between $u$ and a vertex outside $D$.
After attaching $u$, every vertex in $D$ still has one of
the two selected outdegrees.
\end{enumerate}

\end{lemma}
\begin{proof}
(1) Take any vertex $v$ with the prescribed outdegree
and any card isomorphism $\phi\colon T-u\to T-v$.
When attaching $u$, keep all arcs between the surviving
vertices unchanged.
For each surviving vertex $x$, determine the direction
of the arc between $u$ and $x$ according to the following rule:
$
u\to x \text{ in the resulting tournament}
\quad\Longleftrightarrow\quad
v\to\phi(x) \text{ in the original tournament } T.
$

Extend $\phi$ to $\widehat{\phi}$ by setting
$\widehat{\phi}(u)=v$ and keeping $\phi$ unchanged
on all other vertices.
Since $\phi$ maps the surviving vertices bijectively
onto the vertices of $T-v$, $\widehat{\phi}$ is a bijection
from the resulting tournament to $T$.
The arcs between the surviving vertices are preserved by $\phi$,
and the arcs incident with the root $u$ are preserved by
the above attachment rule.
Therefore, $\widehat{\phi}$ is an isomorphism.
In particular, the attached root $u$ has the same outdegree
as $v$ in the original tournament.
Hence this is an admissible attachment with the prescribed
outdegree.

(2) We first prove existence.
Fix a prescribed outdegree and choose a vertex $v$ in the
original tournament $T$ with this outdegree.
Since $T$ is a Kotzig tournament, there exists a card
isomorphism $\phi\colon T-u\to T-v$.
By (1), there exists an admissible attachment such that
the attached root $u$ has the same outdegree as $v$.
Therefore, there exists at least one admissible attachment
with the prescribed outdegree.

We next prove uniqueness.
Suppose that there exist two distinct admissible attachments
in which the attached root $u$ has the same prescribed
outdegree.
Denote the tournaments obtained from these two attachments
by $T_1$ and $T_2$, respectively.

Since both attachments are admissible, there exist
isomorphisms $\widehat{\phi}\colon T_1\to T$ and
$\widehat{\psi}\colon T_2\to T$.
Let
$
v=\widehat{\phi}(u),
w=\widehat{\psi}(u).
$
Since $u$ has the same outdegree in $T_1$ and $T_2$,
and isomorphisms preserve outdegrees, $v$ and $w$
have the same outdegree in $T$.

Consider the fixed card $T-u$.
Restricting $\widehat{\phi}$ and $\widehat{\psi}$ to $T-u$
gives the card isomorphisms
$
\phi\colon T-u\to T-v,
\psi\colon T-u\to T-w,
$
respectively.
Therefore,
$
\alpha=\psi\circ\phi^{-1}
$
is an isomorphism from $T-v$ to $T-w$.

Since $v$ and $w$ have the same outdegree,
by Lemma~\ref{lem:extension}, extending $\alpha$ by $v\mapsto w$
gives an automorphism of $T$.
This automorphism maps $\phi(x)$ to $\psi(x)$.
Hence, for every surviving vertex $x$, we have
$
v\to\phi(x)
\quad\Longleftrightarrow\quad
w\to\psi(x).
$

Moreover, since both $\widehat{\phi}$ and $\widehat{\psi}$
are isomorphisms, we have
\[
\begin{aligned}
u\to x\text{ in }T_1
&\Longleftrightarrow v\to\phi(x)\text{ in }T\\
&\Longleftrightarrow w\to\psi(x)\text{ in }T\\
&\Longleftrightarrow u\to x\text{ in }T_2.
\end{aligned}
\]

Therefore, the arcs between the root $u$ and each surviving
vertex have the same direction in both attachments.
Since the arcs between the surviving vertices are already
identical, we have $T_1=T_2$, contradicting the assumption
that the two attachments are distinct. Consequently, for each prescribed outdegree, there exists
exactly one admissible attachment.

(3) Take either prescribed outdegree, choose a vertex $v$
in the original tournament with this outdegree, and take
a card isomorphism $\phi\colon T-u\to T-v$.
By (1) and (2), $\phi$ determines the unique admissible
attachment with this prescribed outdegree.

Since $L$ and $H$ are consecutive outdegree classes,
the outdegree of any vertex $x$ outside $D$ in the original
tournament is either higher than the outdegrees of both
$u$ and $v$ or lower than both.
By Lemma~\ref{lem:extension} and the fact that the card isomorphism $\phi$
preserves outdegrees, we have
$
d_T^+(x)=d_T^+(\phi(x)),
d_{T-u}^+(x)=d_{T-v}^+(\phi(x)).
$
Therefore,
$
d_T^+(x)-d_{T-u}^+(x)
=d_T^+(\phi(x))-d_{T-v}^+(\phi(x)).
$

Since the difference between the outdegrees is $1$ if and
only if the vertex beats the deleted root, we have
$
x\to u
\quad\Longleftrightarrow\quad
\phi(x)\to v.
$
By the attachment rule in (1), the direction of the arc
between $u$ and $x$ after attaching $u$ is the same as
in the original tournament.
This conclusion applies separately to the two prescribed
outdegrees of the root.

The isomorphism $\phi$ maps each outdegree class outside $D$
onto the corresponding class.
Hence it also maps the remaining surviving vertices in $D$
onto the corresponding surviving vertices in $D$.
Therefore, after attaching $u$, every vertex in $D$ still
has one of the two selected outdegrees.
\end{proof}

\begin{lemma}\label{lem:switch-sets}
Let $T$ be a Kotzig tournament.
Fix two consecutive outdegree classes of $T$, denoted by $L$
and $H$, with $L$ having the lower outdegree, and put
$D=L\cup H$.
For any $u\in D$, there is a unique admissible attachment to the card
$T-u$ that gives $u$ the outdegree of the other class.
Changing the original attachment in $T$ to this attachment
is called switching at $u$.
Let $T'$ be the tournament obtained by switching at $u$,
and define the switch set
$
C_u=\{u\}\cup
\bigl(N_T^+(u)\cap N_{T'}^-(u)\bigr)
\cup
\bigl(N_T^-(u)\cap N_{T'}^+(u)\bigr).
$
Every switch starts from the original tournament $T$.

\begin{enumerate}
\item[(1)] Precisely the vertices in $C_u$ switch between
the low and high outdegree classes.
In the original tournament, among the vertices in $C_u$
other than the root itself, the root beats every low-outdegree
vertex and loses to every high-outdegree vertex.
The number of original low-outdegree vertices and the number
of original high-outdegree vertices in $C_u$ are both $s$,
where $s$ is independent of the choice of the root.

\item[(2)] Any isomorphism of the whole tournament maps
the switch set of a root onto the corresponding switch set
of its image.

\item[(3)] Every vertex $x\in D$ belongs to exactly $s$
switch sets $C_v$ with $v\in H$.
\end{enumerate}
\end{lemma}
\begin{proof}
(1) By the definition of switching, the outdegree of the root
changes.
For every other vertex, only the arc between that vertex and
the root can change.
If this arc is reversed, the outdegree of the vertex increases
or decreases by $1$.
If the arc retains its original direction, the number of wins
remains unchanged.
By Lemma~\ref{lem:root-attachments}, the directions of the arcs between the root
and the vertices outside $D$ remain unchanged.
Therefore, precisely the vertices in $C_u$ change their
outdegrees.

Moreover, by Lemma~\ref{lem:root-attachments}(3), the vertices in $D$ still have
only the two selected outdegrees after switching.
Hence precisely the vertices in $C_u$ switch between
the high and low outdegree classes.
Apart from the root, every original low-outdegree vertex
in $C_u$ gains one win.
This means that it changes from losing to the root to beating
the root, so the root originally beats it.
Apart from the root, every original high-outdegree
vertex in $C_u$ loses one win.
This means that it changes from beating the root to losing
to the root, so it originally beats the root.

Let $a=|C_u\cap H|$ and $b=|C_u\cap L|$.
After switching, $a$ vertices of the original high outdegree
class become low-outdegree vertices, and $b$ vertices of
the original low outdegree class become high-outdegree vertices.
Therefore, the number of high-outdegree vertices after switching is
$
m-a+b.
$
Since the tournaments before and after switching are isomorphic,
the number of vertices in the high outdegree class remains $m$.
Hence
$
m-a+b=m,
$
which implies $a=b$.
Moreover, since $u\in C_u$, we have $a+b\geq 1$.
Therefore, $a=b\geq 1$.

Take any $u,v\in D$ and any card isomorphism
$\theta\colon T-u\to T-v$.
Consider any admissible attachment of the root $u$.
For each surviving vertex $x$, orient the arc incident
with the root $v$ according to the following rule:
$
v\to\theta(x)
\quad\Longleftrightarrow\quad
u\to x\text{ in the above attachment}.
$
Therefore, extending $\theta$ by $u\mapsto v$ gives
an isomorphism between the two resulting tournaments.

Since isomorphisms preserve outdegrees, the attached root $v$
has the same outdegree as the attached root $u$.
By Lemma~\ref{lem:root-attachments}(2), that is, the uniqueness of admissible
attachments, $\theta$ maps the low-outdegree attachment
to the low-outdegree attachment and the high-outdegree
attachment to the high-outdegree attachment.

Therefore, the direction of the arc between $u$ and $x$
differs in the two attachments if and only if the direction
of the arc between $v$ and $\theta(x)$ differs in the
two attachments.
Hence
$
\theta(C_u\setminus\{u\})=C_v\setminus\{v\}.
$
It follows that $|C_u|=|C_v|$.
Therefore, the number $s$ of vertices from each class
is independent of the choice of the root.

(2) Take any isomorphism $\sigma\colon T\to T$
and let $v=\sigma(u)$.
Restricting $\sigma$ to $T-u$ gives a card isomorphism
$\theta\colon T-u\to T-v$.
By the conclusion established in the proof of (1), we have
$
\theta(C_u\setminus\{u\})=C_v\setminus\{v\}.
$
Together with $\sigma(u)=v$, this yields
$
\sigma(C_u)=C_v.
$
The same argument applies to an isomorphism from $T$ to any
tournament isomorphic to $T$: transport the two admissible
attachments along the isomorphism and use their uniqueness
in the image tournament, with the corresponding outdegree
classes.

(3) First count the pairs $(v,x)$ in which the second
coordinate is a low-outdegree vertex.
Counting according to the roots, the switch set of each
of the $m$ high-outdegree roots contains exactly $s$
low-outdegree vertices.
Thus there are $m\times s=ms$ pairs in total.

Next, count according to the vertices in the second coordinate.
For any two low-outdegree vertices, Lemma~\ref{lem:extension} gives
an automorphism that maps the first vertex to the second.
This automorphism preserves the high-outdegree class and,
by (2), maps the switch sets of high-outdegree roots
containing the first vertex bijectively onto those containing
the second vertex.
Therefore, every low-outdegree vertex occurs in the same
number of pairs, denoted by $q$.
Since there are $m$ low-outdegree vertices, the total number
of pairs is $mq$.

Consequently, $ms=mq$.
Cancelling $m$ gives $q=s$.
Now let the second coordinate be a high-outdegree vertex.
By a similar argument, we also obtain $q=s$.
\end{proof}

For each root $u\in L\cup H$ and every vertex $x\in V(T)$,
define
$
f_u(x)=
\begin{cases}
1,&x\in C_u\cap L,\\
-1,&x\in C_u\cap H,\\
0,&x\notin C_u.
\end{cases}
S_u(x)=\sum_{x\to y}f_u(y).
$

\begin{lemma}\label{lem:outneighbor-sums}
Let $T$ be a Kotzig tournament, and let $L$ and $H$ be
consecutive outdegree classes, with $L$ having the lower
outdegree.
Fix a root $u\in L\cup H$ and put
$s=|C_u\cap L|=|C_u\cap H|$.
Use the outdegree classes and arcs of the original tournament
before switching.

\begin{enumerate}
\item[(1)] If $u\in H$, then
$S_u(x)=s\mathbf{1}_{\{x=u\}}$.

\item[(2)] If $u\in L$, then
$
\sum_{y\to x}f_u(y)=-s\mathbf{1}_{\{x=u\}}.
$
\end{enumerate}
Consequently, for every vertex $x$, we have
$
S_u(x)=
\begin{cases}
s\mathbf{1}_{\{x=u\}},&u\in H,\\
s\mathbf{1}_{\{x=u\}}-f_u(x),&u\in L.
\end{cases}
$
\end{lemma}
\begin{proof}
(1) For any $x\ne u$, compare the number of wins of $x$
against the high outdegree class before and after switching.
By Proposition~\ref{prop:mp-outdegrees}, if the outdegree of $x$ does not exceed
that of the high outdegree class, then $x$ has exactly
$\frac{|H|-1}{2}$ wins against this class; otherwise, it has
exactly $\frac{|H|-1}{2}+1$ wins.

By Lemma~\ref{lem:root-attachments}(3), switching does not change the outdegrees
of the vertices outside $D$, and the vertices in $D$
still have only the two selected outdegrees after switching.
Thus the outdegree of $x$ is either no greater than that of
the selected high outdegree class both before and after
switching, or greater than that of this class in both cases.
Therefore, $x$ has the same number of wins against the
high outdegree class before and after switching.

Let $T'$ be the tournament obtained after switching, and
let $H'$ be its high outdegree class.
By Lemma~\ref{lem:switch-sets}, precisely the vertices in $C_u$ switch
between the high and low outdegree classes. Hence
$
H'=(H\setminus C_u)\cup(C_u\cap L).
$
The high outdegree class before switching is
$
H=(H\setminus C_u)\cup(C_u\cap H).
$

Since switching can only change the arcs incident with
the root $u$, and $u\notin H'$, for any $x\ne u$
and $y\in H'\setminus\{x\}$, the direction of the arc
between $x$ and $y$ remains unchanged before and after
switching.
Therefore,
$
|N_{T'}^+(x)\cap H'|
=
|N_T^+(x)\cap H'|.
$

Since $x$ has the same number of wins against the high
outdegree class before and after switching, we have
\[
\begin{aligned}
0
&=|N_{T'}^+(x)\cap H'|-|N_T^+(x)\cap H|\\
&=|N_T^+(x)\cap H'|-|N_T^+(x)\cap H|\\
&=|N_T^+(x)\cap(H\setminus C_u)|
  +|N_T^+(x)\cap C_u\cap L|\\
&\quad-|N_T^+(x)\cap(H\setminus C_u)|
  -|N_T^+(x)\cap C_u\cap H|\\
&=|N_T^+(x)\cap C_u\cap L|
  -|N_T^+(x)\cap C_u\cap H|\\
&=S_u(x).
\end{aligned}
\]
Therefore, $S_u(x)=0$ for every $x\ne u$.

If $x=u$, then by Lemma~\ref{lem:switch-sets}, in the original tournament,
$u$ beats all the $s$ low-outdegree vertices in $C_u$,
but beats none of the high-outdegree vertices in $C_u$.
Hence
$
S_u(u)=s.
$

Combining the two cases gives the high-root formula of
the lemma:
$
S_u(x)=s\ind{x=u}.
$

(2) This time, start again with the original tournament
and reverse every arc. Reversing both the original tournament and the tournament
obtained by switching at $u$ preserves their isomorphism.
By the uniqueness of admissible attachments in
Lemma~\ref{lem:root-attachments}(2), switching at $u$
in the reversed tournament gives precisely the reversal
of the original switched tournament.
Hence the switch set $C_u$ remains unchanged.
We can therefore apply the formula in (1).
There are two changes.
First, if $x$ beats $y$ in the reversed tournament, then
$y$ beats $x$ in the original tournament.
Second, after reversal, the high and low outdegree classes
are interchanged, and the weights $+1$ and $-1$ in the
switch set are also interchanged.

Therefore, translating the formula in (1) back into
the original tournament gives
$
\sum_{y\to x}f_u(y)=-s\ind{x=u}.
$

Since the total weight of all vertices is zero, we have
$$
\underbrace{0}_{\text{total weight}}
=
\underbrace{f_u(x)}_{\text{weight of }x}
+
\underbrace{(-s\ind{x=u})}_{\text{weight sum of vertices beating }x}
+
\underbrace{S_u(x)}_{\text{weight sum of vertices beaten by }x}.
$$

Rearranging gives
$
S_u(x)=s\ind{x=u}-f_u(x).
$
\end{proof}

In the two-vertex tournament with $b\to a$, switching at the low
root $a$ gives $a\to b$, so $C_a=\{a,b\}$. Here $f_a(a)=1$,
$f_a(b)=-1$, $S_a(a)=0$ and $S_a(b)=1$. These values illustrate
why the low-root formula includes the term $-f_a(x)$.

Fix adjacent outdegree classes $L,H$ as in Lemma~\ref{lem:switch-sets}, with
their switch sets $C_u$. We use intersections to group the switch sets into blocks. A root $u$ is called a low-outdegree root if $u\in L$,
and a high-outdegree root if $u\in H$.

\begin{lemma}\label{lem:intersection-rules}
Let $T$ be a Kotzig tournament, and let $L$ and $H$ be
consecutive outdegree classes, with $L$ having the lower
outdegree.
For each $x\in L\cup H$, let $C_x$ be the switch set at $x$
for these two classes, and put
$s=|C_x\cap L|=|C_x\cap H|$.

\begin{enumerate}
\item[(1)] For any $u\in L$ and $v\in H$, we have
$
v\in C_u\quad\Longleftrightarrow\quad u\in C_v.
$

\item[(2)] For any two distinct vertices $u,v\in H$, we have
$
C_u\cap C_v\ne\varnothing
\quad\Longleftrightarrow\quad
v\in C_u\text{ or }u\in C_v.
$
Moreover, if $C_u\cap C_v\ne\varnothing$, then
$|C_u\cap C_v|=s$.

\item[(3)] For each $v\in H$, there are exactly $2s-2$
vertices $w\in H\setminus\{v\}$ such that
$C_v\cap C_w\ne\varnothing$.
\end{enumerate}
\end{lemma}
\begin{proof}
Let $r=|C_u\cap C_v|$.
Each switch set contains $s$ low-outdegree vertices and
$s$ high-outdegree vertices, so
$
\sum_x f_u(x)=\sum_y f_v(y)=0.
$

For $x\in C_u\cap C_v$, we have
$f_u(x)=f_v(x)\in\{-1,1\}$, and hence $f_u(x)f_v(x)=1$.
For $x\notin C_u\cap C_v$, we have $f_u(x)=0$ or $f_v(x)=0$.
Therefore,
$
\sum_x f_u(x)f_v(x)=r.
$

Consequently,
\[
\begin{aligned}
0
&=\left(\sum_x f_u(x)\right)
  \left(\sum_y f_v(y)\right)\\
&=\sum_x f_u(x)f_v(x)
+\sum_{x\to y}
\bigl[f_u(x)f_v(y)+f_v(x)f_u(y)\bigr]\\
&=r+\sum_x f_u(x)S_v(x)
+\sum_x f_v(x)S_u(x).
\end{aligned}
\]

(1) Suppose that $u$ is a low-outdegree root and $v$
is a high-outdegree root.
By Lemma~\ref{lem:outneighbor-sums}, we have
$
S_v(x)=s\ind{x=v},
S_u(x)=s\ind{x=u}-f_u(x).
$

Substituting these formulas into the above identity gives
$
0=r+s f_u(v)+s f_v(u)-r
=s\bigl[f_u(v)+f_v(u)\bigr].
$
Since $s>0$, we have $f_u(v)+f_v(u)=0$.
If $v\in C_u$, then $f_u(v)=-1$.
It follows that $f_v(u)=+1$ and $u\in C_v$.
The converse also holds.
This proves the conclusion.

(2) Suppose that $u$ and $v$ are distinct
high-outdegree roots.
By Lemma~\ref{lem:outneighbor-sums}, we have
$
S_v(x)=s\ind{x=v},
S_u(x)=s\ind{x=u}.
$
Substituting these formulas into the above identity gives
$
0=r+s f_u(v)+s f_v(u),
$
i.e.,
$
r=-s f_u(v)-s f_v(u).
$

Since both $u$ and $v$ are high-outdegree vertices,
if $v\in C_u$, then $f_u(v)=-1$, and if $u\in C_v$,
then $f_v(u)=-1$.
By Lemma~\ref{lem:switch-sets}, in the original tournament, $u$ loses to
every high-outdegree vertex in $C_u\setminus\{u\}$,
and $v$ loses to every high-outdegree vertex in
$C_v\setminus\{v\}$.
Therefore, if $v\in C_u$, then $v\to u$ in the original
tournament.
If $u\in C_v$, then $u\to v$ in the original tournament.

Since there is exactly one arc between any two distinct
vertices, at most one of these two cases can occur.
If neither case occurs, then $r=0$.
If exactly one case occurs, then $r=s$.
This proves the conclusion.

%
%

(3) Fix a high-outdegree root $v$.
Count the pairs $(x,w)$, where $w$ is another
high-outdegree root and $x\in C_w\cap C_v$.

First, count according to $x$.
By Lemma~\ref{lem:switch-sets}, $x$ belongs to exactly $s$ switch sets
of high-outdegree roots.
Excluding $v$, there remain exactly $s-1$ other
high-outdegree roots.
Thus there are $2s(s-1)$ pairs in total.

Next, count according to the other high-outdegree root $w$.
By (2), every switch set that intersects $C_v$ has an
intersection of size $s$ with $C_v$.
Therefore, the number of other high-outdegree roots
whose switch sets intersect $C_v$ is
$
\frac{2s(s-1)}{s}=2s-2.
$
\end{proof}

\begin{lemma}\label{lem:nonneighbor-intersections}
Let $L$ and $H$ be consecutive outdegree classes of a Kotzig tournament
$T$, with $L$ the lower class. For $x\in L\cup H$, write $C_x$ for
the switch set at $x$ for these two classes, and let $s$ be the
common number of vertices of each class in a switch set. Then for any $u\in L$, at most $s-1$ vertices $v\in H\setminus C_u$
satisfy $C_v\cap C_u\ne\varnothing$.
\end{lemma}
\begin{proof}
Fix a low-outdegree root $u\in L$, and let $T'$ be the
tournament obtained by switching at $u$.
Since $T'\cong T$, the common number $s$ of vertices
from each outdegree class in a switch set is the same
in $T$ and $T'$, by Lemma~\ref{lem:switch-sets}(2).
Take any $v\in H\setminus C_u$ such that
$C_v\cap C_u\ne\varnothing$.
By Lemma~\ref{lem:switch-sets}, the outdegree class of $v$ remains unchanged
after switching, so $v$ is still a high-outdegree vertex
in $T'$.
By Lemma~\ref{lem:intersection-rules}, $v\notin C_u$ implies $u\notin C_v$.

Let $C_v$ and $C'_v$ denote the switch sets at the root $v$
in $T$ and $T'$, respectively, and let $f_v$ and $f'_v$
be the corresponding weight functions.
Since $u\notin C_v$, we have $f_v(u)=0$.
Suppose that $u\notin C'_v$. Then $f'_v(u)=0$.
Let $F=T-u=T'-u$.

Since both weight functions have total weight zero,
and the deleted vertex $u$ has weight zero under both
weight functions, we have
$
\sum_{x\in V(F)}f_v(x)
=
\sum_{x\in V(F)}f'_v(x)=0.
$

Since $v$ is a high-outdegree vertex in both $T$ and $T'$,
by Lemma~\ref{lem:outneighbor-sums} and the fact that $f_v(u)=f'_v(u)=0$,
we obtain
$
\sum_{\substack{x\to y\\ \text{in }F}}f_v(y)
=
\sum_{\substack{x\to y\\ \text{in }F}}f'_v(y)
=s\ind{x=v}.
$

For each $x\in V(F)$, let
$
p(x)=f_v(x)-f'_v(x).
$
By the above two equalities, we obtain
$
\sum_{x\in V(F)}p(x)=0,
\sum_{\substack{x\to y\\ \text{in }F}}p(y)=0
\quad (x\in V(F)).
$

Consequently,
\[
\begin{aligned}
0
&=\left(\sum_{x\in V(F)}p(x)\right)^2=\left(\sum_{x\in V(F)}p(x)\right)
  \left(\sum_{y\in V(F)}p(y)\right)\\
&=\sum_{x\in V(F)}\sum_{y\in V(F)}p(x)p(y)=\sum_{x\in V(F)}p(x)^2
  +\sum_{\substack{x,y\in V(F)\\x\ne y}}p(x)p(y)\\
&=\sum_{x\in V(F)}p(x)^2
  +\sum_{\substack{x\to y\\\text{in }F}}
  [p(x)p(y)+p(y)p(x)]=\sum_{x\in V(F)}p(x)^2
  +2\sum_{\substack{x\to y\\\text{in }F}}p(x)p(y)\\
&=\sum_{x\in V(F)}p(x)^2
  +2\sum_{x\in V(F)}p(x)
  \sum_{\substack{x\to y\\\text{in }F}}p(y)\\
&=\sum_{x\in V(F)}p(x)^2.
\end{aligned}
\]
Therefore, $p(x)=0$ for every $x\in V(F)$, that is,
$
f_v(x)=f'_v(x)
 (x\in V(F)).
$

By Lemma~\ref{lem:switch-sets}, the vertices in $C_u$ switch between
the high and low outdegree classes.
Therefore, for any $x\in C_u\setminus\{u\}$,
if both $f_v(x)$ and $f'_v(x)$ are nonzero, then they
have opposite signs.
Together with $f_v(x)=f'_v(x)$, this implies
$
f_v(x)=f'_v(x)=0.
$
Moreover, since $f_v(u)=0$, we have
$
C_u\cap C_v=\varnothing,
$
which contradicts $C_v\cap C_u\ne\varnothing$.

Therefore, $u\in C'_v$.
Let
$
A=\{v\in H\setminus C_u:C_v\cap C_u\ne\varnothing\},
B=\{v\in H':u\in C'_v\},
$
where $H'$ is the high outdegree class after switching.

By the above argument, every $v\in A$ remains a
high-outdegree vertex in $T'$ and satisfies $u\in C'_v$.
Hence $A\subseteq B$.
Moreover, since $u\notin A$ but $u\in B$, we have
$
A\subseteq B\setminus\{u\}.
$
By Lemma~\ref{lem:switch-sets}, $|B|=s$. Therefore,
$
|A|\leq |B|-1=s-1.
$
\end{proof}

\Needspace{8\baselineskip}
\begin{proposition}\label{prop:blocks}
Let $L$ and $H$ be consecutive outdegree classes of a Kotzig tournament
$T$, with $L$ the lower class. For $x\in L\cup H$, write $C_x$ for
the switch set at $x$ for these two classes, and let $s$ be the
common number of vertices of each class in a switch set.

(1)If $u\in L$ and $v\in H\setminus C_u$, then $|C_u\cap C_v|$ is $0$ or $s$.

(2)The switch sets $C_v$ with roots $v\in H$ split into families. Any two sets in
one family meet, and sets from distinct families are disjoint.
The unions of the families partition $L\cup H$. Call these unions
the blocks.

(3)Each block contains $2s-1$ points from each class,
and every switch set is contained in the block of its root.

(4)Every automorphism of $T$ permutes the blocks.
\end{proposition}
\begin{proof}
Fix a low-outdegree root $u$ and let $Q=C_u\setminus\{u\}$.
Thus $\lvert Q\rvert=2s-1$.
Let $A$ be the set of all high-outdegree roots whose switch
sets intersect $Q$.
Clearly, all the $s$ high-outdegree vertices in $C_u$
belong to $A$.

If a high-outdegree root $v$ lies outside $C_u$, then
Lemma~\ref{lem:intersection-rules} implies that $u\notin C_v$.
Hence $C_v\cap Q=C_v\cap C_u$.
By Lemma~\ref{lem:nonneighbor-intersections}, there are at most $s-1$ such high-outdegree
roots whose switch sets intersect $Q$.
Therefore,
$\lvert A\rvert\leq s+(s-1)=2s-1$.

(1) We first show that $|C_v\cap Q|\leq s$ for every
$v\in H$.
By Lemma~\ref{lem:switch-sets}, all the low-outdegree vertices in $Q$
lose to $u$, and all the high-outdegree vertices in $Q$
beat $u$.
Thus the low-outdegree vertices in $C_v\cap Q$ beaten
by $u$ are among the low-outdegree vertices of $C_v$
beaten by $u$, and the high-outdegree vertices in
$C_v\cap Q$ that beat $u$ are among the high-outdegree
vertices of $C_v$ that beat $u$.
By Lemma~\ref{lem:outneighbor-sums}, since $v$ is a high-outdegree root and
$u\ne v$, we have $S_v(u)=0$.
Hence $u$ beats the same number of low-outdegree and
high-outdegree vertices in $C_v$.
Replacing the number of low-outdegree vertices in the
upper bound by this equal number of high-outdegree
vertices, we obtain
\[
\begin{aligned}
\lvert C_v\cap Q\rvert
&\leq \lvert N^+(u)\cap C_v\cap L\rvert
  +\lvert N^-(u)\cap C_v\cap H\rvert\\
&\leq \lvert N^+(u)\cap C_v\cap H\rvert
  +\lvert N^-(u)\cap C_v\cap H\rvert\\
&=s.
\end{aligned}
\]

Count the pairs $(v,x)$, where $v$ is a high-outdegree
root and $x\in C_v\cap Q$.
Counting according to the vertices $x$ in $Q$, by
Lemma~\ref{lem:switch-sets}, every vertex belongs to exactly $s$ switch
sets of high-outdegree roots.
Since $Q$ contains $2s-1$ vertices, there are
$s(2s-1)$ pairs in total.

Counting according to the high-outdegree roots $v$,
each root contributes at most $s$ pairs, so the total
number of pairs is at most $s\lvert A\rvert$.
Consequently,
$
s(2s-1)
=\sum_{v\in A}\lvert C_v\cap Q\rvert
\leq s\lvert A\rvert
\leq s(2s-1).
$
It follows that $\lvert A\rvert=2s-1$ and that every
$v\in A$ satisfies $\lvert C_v\cap Q\rvert=s$.
For a high-outdegree root $v$ outside $C_u$, its
switch set intersects $C_u$ precisely in its
intersection with $Q$.
Therefore, if $v\in A$, the intersection has size $s$,
whereas if $v\notin A$, the intersection is empty.

(2) For any two distinct roots $v,w\in A$, we have
$|C_v\cap Q|=|C_w\cap Q|=s$.
If $|C_v\cap C_w|=0$, then these two sets would require
$2s$ vertices in $Q$.
However, $|Q|=2s-1$.
Therefore, $|C_v\cap C_w|\ne 0$, and hence $C_v$
and $C_w$ intersect.

By Lemma~\ref{lem:intersection-rules}, the switch set of each high-outdegree
root $v$ intersects exactly $2s-2$ switch sets of
other high-outdegree roots.
There are already exactly $2s-2$ high-outdegree roots
in $A$ other than $v$, and the switch set of each
of them intersects $C_v$.
Therefore, no switch set outside the group intersects
any switch set within the group.

Given a high-outdegree root $v$, choose any low-outdegree
vertex $u$ in $C_v$.
By the mutual membership relation in Lemma~\ref{lem:intersection-rules},
we have $v\in C_u$.
Moreover, since $v\ne u$, the vertex $v$ belongs to $Q$
and also to its own switch set $C_v$.
Therefore, the group $A$ constructed from this low-outdegree
root contains $v$.
Hence every high-outdegree root belongs to such a group.

Suppose that two groups both contain $v$.
As shown above, for a given vertex $v$ in a group,
the group consists precisely of $v$ itself and all the
high-outdegree roots whose switch sets intersect $C_v$.
Therefore, the two groups have exactly the same members.
Hence two groups sharing a high-outdegree root are
in fact the same group.

Consequently, every high-outdegree root belongs to some
group, and any two distinct groups have no common
high-outdegree root.
Thus the distinct groups form a partition of $H$.

Moreover, since any two switch sets within the same group
intersect, whereas a switch set within a group is disjoint
from every switch set of a high-outdegree root outside
that group, all the switch sets of high-outdegree roots
can be partitioned into several groups such that any two
sets within the same group intersect and sets from
distinct groups are disjoint.

(3) By Lemma~\ref{lem:switch-sets}, every vertex in $L\cup H$
belongs to at least one switch set of a high-outdegree root.
Therefore, the unions of all the groups cover $L\cup H$.

Let
$
B=\bigcup_{v\in A}C_v.
$
For any $v\in A$, since $v\in C_v$, we have $v\in B\cap H$.
Hence
$
A\subseteq B\cap H.
$
Conversely, take any $w\in B\cap H$.
Since $B=\bigcup_{v\in A}C_v$, there exists some $v\in A$
such that $w\in C_v$.
Moreover, since $w\in C_w$, we have
$
w\in C_v\cap C_w.
$
If $w\notin A$, then the switch set $C_v$ within the
group intersects the switch set $C_w$ of a high-outdegree
root outside the group, contradicting the conclusion
already established in (2).
Therefore, $w\in A$, and hence
$
B\cap H\subseteq A.
$
Combining the two inclusions gives $B\cap H=A$.
Consequently,
$
|B\cap H|=|A|=2s-1.
$

Count the pairs $(v,x)$, where $v\in A$ and $x$ is a
low-outdegree vertex in $C_v$.
Counting according to the roots, each root contributes
$s$ pairs, giving $s\lvert A\rvert$ pairs.
Counting according to the low-outdegree vertices, by
Lemma~\ref{lem:switch-sets}, every low-outdegree vertex belongs to exactly
$s$ switch sets of high-outdegree roots.
Moreover, all these switch sets belong to the same group;
otherwise, two distinct groups would share this vertex.
Thus the number of pairs is also $s\lvert L\cap B\rvert$.
Equating these two counts gives
$
\lvert L\cap B\rvert=\lvert A\rvert=2s-1.
$

For a high-outdegree root, this follows directly from
the construction of the blocks.
For a low-outdegree root $u$, use $Q=C_u\setminus\{u\}$
to construct its corresponding group.
Every vertex in $Q$ belongs to at least one switch set
of a high-outdegree root, and every such switch set
containing that vertex must intersect $Q$.
Therefore, it belongs to this group.
Choose any high-outdegree vertex $v$ in $C_u$.
By Lemma~\ref{lem:intersection-rules}, we have $u\in C_v$.
Hence all the vertices in $C_u$ belong to the same
block containing $u$.

(4) By Lemma~\ref{lem:switch-sets}, an isomorphism of the whole tournament
preserves the switch sets and hence preserves which
switch sets intersect.
It therefore maps each entire group of switch sets and
its union onto the corresponding group and its union.
Consequently, automorphisms permute the blocks.
\end{proof}

An isomorphism preserves the switch sets by
Lemma~\ref{lem:switch-sets}. It preserves which sets meet,
and hence carries each family and its union onto a
counterpart. In particular an automorphism permutes the blocks.

\section{Proof of Theorem~\ref{thm:main}}\label{sec:classification}
\begin{lemma}\label{lem:within-sides}
Let $L$ and $H$ be consecutive outdegree classes of a Kotzig tournament
$T$, with $L$ the lower class. Let $B$ be a block of the partition
of $L\cup H$, and write
$L_B=L\cap B$ and $H_B=H\cap B$. For $x\in B$, let $C_x$ be its
switch set for $L,H$, and let $s$ be the common number of vertices
of each class in a switch set. Both $T[L_B]$ and $T[H_B]$ are
regular of outdegree $s-1$, and
\begin{equation*}
\begin{aligned}
 C_x\cap L_B&=\{x\}\cup(N^+(x)\cap L_B) &&(x\in L_B),\\
 C_x\cap H_B&=\{x\}\cup(N^-(x)\cap H_B) &&(x\in H_B).
\end{aligned}
\end{equation*}
\end{lemma}

\begin{proof}
Take any $x,y\in L_B$.
By Lemma~\ref{lem:extension}, there exists an automorphism $\sigma$ of $T$
such that $\sigma(x)=y$.
By Proposition~\ref{prop:blocks}, automorphisms permute the blocks.
Since $x$ and $y$ belong to the same block $B$, we have
$\sigma(B)=B$.
Moreover, since automorphisms preserve vertex outdegrees,
we have $\sigma(L)=L$.
Therefore,
$
\sigma(L_B)=\sigma(B\cap L)=\sigma(B)\cap\sigma(L)=B\cap L=L_B.
$

This shows that the restriction of $\sigma$ to $L_B$
is an automorphism of the induced tournament $T[L_B]$.
Hence
$
|N_T^+(x)\cap L_B|
=
|N_T^+(y)\cap L_B|.
$

Since $x,y\in L_B$ are arbitrary, every low-outdegree
vertex has the same outdegree within the low-outdegree side.
The same argument applies to the high-outdegree side.
Therefore, the tournaments induced by the two sides
are both regular.

Now denote the common outdegree of each vertex within
its own side by $d$.
This side contains $2s-1$ vertices.
Counting the arcs according to their initial vertices,
the number of arcs is $(2s-1)d$.
Counting according to pairs of vertices, since every two
distinct vertices determine exactly one arc, the number
of arcs is also $(2s-1)(2s-2)/2$.
Equating these two expressions and cancelling $2s-1$,
we obtain $d=s-1$.
Each vertex has $2s-2$ opponents within its own side.
Subtracting its $s-1$ wins leaves $s-1$ losses.

For $x\in L_B$, by Lemma~\ref{lem:switch-sets},
$C_x$ contains $s$ low-outdegree vertices,
of which $s-1$ lose to $x$.
Proposition~\ref{prop:blocks} ensures that all these vertices belong
to the same block, so they all belong to $L_B$.
Since $x$ has exactly $s-1$ wins within the low-outdegree
side, these vertices account for all its out-neighbors
within the low-outdegree side.
Hence
$
C_x\cap L_B
=\{x\}\cup\bigl(N^+(x)\cap L_B\bigr).
$
Similarly, for $x\in H_B$, we obtain
$
C_x\cap H_B
=\{x\}\cup\bigl(N^-(x)\cap H_B\bigr).
$
\end{proof}

\begin{proposition}\label{prop:components-are-modules}
Let $L$ and $H$ be consecutive outdegree classes of a Kotzig tournament
$T$, with $L$ the lower class. Let $B$ be a block of the partition
of $L\cup H$. Put
$L_B=L\cap B$ and $H_B=H\cap B$, and let $C_x$ denote the
switch set at $x$ for these two classes. Then

(1)for every $x\in B$,
\begin{equation*}
C_x\setminus\{x\}=(N^+(x)\cap L_B)\cup (N^-(x)\cap H_B).
\end{equation*}

(2) $B$ is a module of
$T$. In other words, every vertex outside $B$ beats all of $B$
or loses to all of $B$.
\end{proposition}
\begin{proof}
(1) By Lemma~\ref{lem:switch-sets} and Proposition~\ref{prop:blocks}, every vertex in
the block belongs to exactly $s$ switch sets of
high-outdegree roots in this block, whereas every vertex
outside the block belongs to none of these switch sets.
Therefore, by the definition of $f_v(y)$, we have
$
\sum_{v\in H_B}f_v(y)
=
\begin{cases}
s,&y\in L_B,\\
-s,&y\in H_B,\\
0,&y\notin B.
\end{cases}
$

For any $x\in V(T)$, interchanging the order of summation
gives
\[
\begin{aligned}
\sum_{v\in H_B}S_v(x)
&=\sum_{v\in H_B}\sum_{y\in N^+(x)}f_v(y)=\sum_{y\in N^+(x)}\sum_{v\in H_B}f_v(y)\\
&=\sum_{y\in N^+(x)\cap L_B}s
-\sum_{y\in N^+(x)\cap H_B}s=s|N^+(x)\cap L_B|
-s|N^+(x)\cap H_B|.
\end{aligned}
\]

On the other hand, by Lemma~\ref{lem:outneighbor-sums}, we have
$
\sum_{v\in H_B}S_v(x)
=\sum_{v\in H_B}s\ind{x=v}
=s\ind{x\in H_B}.
$
Combining the above two equalities and cancelling $s$,
we obtain
$
|N^+(x)\cap L_B|-|N^+(x)\cap H_B|
=\ind{x\in H_B}.
$

Consider a low-outdegree root $u\in L_B$.
By Lemma~\ref{lem:within-sides}, we have
$
|N^+(u)\cap L_B|=|C_u\cap L_B|-1=s-1.
$
Thus $u$ has $s-1$ wins within the low-outdegree side.
Applying the above formula to $u$, we obtain
$
\lvert N^+(u)\cap L_B\rvert
-\lvert N^+(u)\cap H_B\rvert=0.
$
Hence $u$ also has $s-1$ wins against the high-outdegree
side.
Since the high-outdegree side contains $2s-1$ vertices,
$u$ has exactly $s$ losses against this side.
Moreover, by Lemma~\ref{lem:switch-sets}, all the $s$ high-outdegree
vertices in $C_u$ beat $u$, accounting for exactly
these $s$ losses.
Hence
$
(C_u\setminus\{u\})\cap H_B=N^-(u)\cap H_B.
$
By Lemma~\ref{lem:within-sides}, we have
$
(C_u\setminus\{u\})\cap L_B=N^+(u)\cap L_B.
$
This proves the conclusion for a low-outdegree root.
Now consider a high-outdegree root $x\in H_B$.
By Lemma~\ref{lem:within-sides}, we have
$
|N^+(x)\cap H_B|=s-1.
$
Since $x\in H_B$, the above formula gives
$
|N^+(x)\cap L_B|-|N^+(x)\cap H_B|=1.
$
Hence
$
|N^+(x)\cap L_B|=s.
$
By Lemma~\ref{lem:switch-sets}, all the $s$
low-outdegree vertices in $C_x$ lose to $x$.
Since $C_x\subseteq B$ and $x\in H_B$, these account for
all the out-neighbors of $x$ in $L_B$. Therefore,
$
(C_x\setminus\{x\})\cap L_B=N^+(x)\cap L_B.
$
Moreover, by Lemma~\ref{lem:within-sides},
$
(C_x\setminus\{x\})\cap H_B=N^-(x)\cap H_B.
$
This proves the conclusion for a high-outdegree root.

(2) Let $z$ be a vertex outside the block $B$, let $E$
be the set of vertices in $B$ beaten by $z$, and put
$F=E\cap L_B$.
Applying
$
|N^+(x)\cap L_B|-|N^+(x)\cap H_B|
=\ind{x\in H_B}
$
to $x=z$, we obtain
$
|N^+(z)\cap L_B|-|N^+(z)\cap H_B|=0.
$
Denote their common value by $a$.

For any $x\in B$, by Proposition~\ref{prop:blocks}, we have
$C_x\subseteq B$.
Since $z\notin B$, we have $z\ne x$ and $z\notin C_x$.
Hence $\ind{z=x}=0$ and $f_x(z)=0$.
Therefore, by Lemma~\ref{lem:outneighbor-sums},
$
S_x(z)=
\begin{cases}
s\ind{z=x}=0,&x\in H,\\
s\ind{z=x}-f_x(z)=0,&x\in L.
\end{cases}
$
Thus, regardless of whether $x$ is a high-outdegree root
or a low-outdegree root, we have $S_x(z)=0$.
In other words, $E$ contains the same number of
low-outdegree and high-outdegree vertices from $C_x$.

By (1), we have
$
N_T^+(x)\cap L_B
=(C_x\setminus\{x\})\cap L_B.
$
Taking the intersection of both sides with $E$ gives
\[
\begin{aligned}
N_T^+(x)\cap E\cap L_B
&=(N_T^+(x)\cap L_B)\cap E\\
&=(C_x\setminus\{x\})\cap L_B\cap E\\
&=(E\cap C_x\cap L_B)\setminus\{x\}.
\end{aligned}
\]
Since $x\in C_x$ and $F=E\cap L_B$, we have
$
|N_T^+(x)\cap E\cap L_B|
=|E\cap C_x\cap L_B|-\ind{x\in F}.
$

By (1), we have
$
N_T^-(x)\cap H_B
=(C_x\setminus\{x\})\cap H_B.
$
Moreover, since $x\in C_x$, we obtain
\[
\begin{aligned}
N_T^+(x)\cap H_B
&=H_B\setminus
\bigl[(N_T^-(x)\cap H_B)
\cup(\{x\}\cap H_B)\bigr]\\
&=H_B\setminus
\bigl[((C_x\setminus\{x\})\cap H_B)
\cup(\{x\}\cap H_B)\bigr]\\
&=H_B\setminus
\bigl[((C_x\setminus\{x\})\cup\{x\})\cap H_B\bigr]\\
&=H_B\setminus(C_x\cap H_B)\\
&=H_B\setminus C_x.
\end{aligned}
\]

Taking the intersection of both sides with $E$ gives
\[
\begin{aligned}
N_T^+(x)\cap E\cap H_B
&=(N_T^+(x)\cap H_B)\cap E\\
&=(H_B\setminus C_x)\cap E\\
&=(E\cap H_B)\setminus C_x.
\end{aligned}
\]
Since $|E\cap H_B|=a$, we have
$
|N_T^+(x)\cap E\cap H_B|
=a-|E\cap C_x\cap H_B|.
$

Adding these two terms, the two equal quantities obtained
in the preceding step cancel, giving
\[
\begin{aligned}
|N^+(x)\cap E|
&=|E\cap C_x\cap L_B|-\ind{x\in F}
+a-|E\cap C_x\cap H_B|\\
&=a-\ind{x\in F}.
\end{aligned}
\]
Thus we obtain the number of vertices in $E$ beaten
by each vertex $x$ in the block.

Take a low-outdegree root $u\in L_B$.
For all arcs $x\to y$ whose terminal vertices belong
to $E$, we calculate
$\sum\limits_{\substack{x\to y\\y\in E}}f_u(x)$.
Counting according to the terminal vertices $y$, by
Lemma~\ref{lem:outneighbor-sums}, only $y=u$ contributes $-s$.
Hence the value is $-s\ind{u\in F}$.

Counting according to the initial vertices $x$, the
number of times the same weight is counted equals
the number of vertices in $E$ beaten by $x$.
Hence the value is
$\sum\limits_{x\in B}f_u(x)|N^+(x)\cap E|$.
Equating these two expressions and substituting
$|N^+(x)\cap E|=a-\ind{x\in F}$, we obtain
\[
\begin{aligned}
-s\ind{u\in F}
&=\sum_{\substack{x\to y\\y\in E}}f_u(x)=\sum_{x\in B}f_u(x)|N^+(x)\cap E|\\
&=\sum_{x\in B}f_u(x)\bigl[a-\ind{x\in F}\bigr]=a\sum_{x\in B}f_u(x)
-\sum_{x\in B}f_u(x)\ind{x\in F}\\
&=-\sum_{x\in F}f_u(x)=-\sum_{x\in F\cap C_u}f_u(x)
-\sum_{x\in F\setminus C_u}f_u(x)\\
&=-\sum_{x\in F\cap C_u}1
-\sum_{x\in F\setminus C_u}0=-|F\cap C_u|.
\end{aligned}
\]

Therefore, if $u\in F$, then $|F\cap C_u|=s$.
Since $C_u$ contains exactly $s$ low-outdegree vertices,
all the $s$ low-outdegree vertices in $C_u$ belong to $F$.
If $u\notin F$, then $|F\cap C_u|=0$.

Take any two low-outdegree vertices $u,v$ in the block,
and assume without loss of generality that $u\to v$.
By Lemma~\ref{lem:within-sides}, we have
$
v\in N^+(u)\cap L_B\subseteq C_u.
$
Hence either both $u$ and $v$ belong to $F$ or neither
belongs to $F$.
Therefore, $F$ is either empty or the entire low-outdegree
side.
Since we have already shown that $E$ contains the same
number of high-outdegree and low-outdegree vertices,
it follows that $E$ is either empty or the entire block $B$.
This proves the conclusion.
\end{proof}

\begin{proposition}[\cite{BBS}]\label{prop:between-modules}
Between two disjoint nonempty modules of a tournament, all arcs
go in the same direction.
\end{proposition}

Any two parts of a partition into modules are disjoint. By
Proposition~\ref{prop:between-modules}, their common arc direction
defines the corresponding arc of the quotient.

\begin{proposition}\label{prop:at-least-three-classes}
If a Kotzig tournament $T$ has $\ell\ge3$ outdegree classes, then
$T\cong R[Tr_\ell]$ for a vertex-transitive tournament $R$.
\end{proposition}
\begin{proof}
Fix two consecutive outdegree classes $L=V_i$ and
$H=V_{i+1}$.
By Proposition~\ref{prop:blocks}, $L\cup H$ is partitioned into
several blocks, and each block $B$ satisfies
$
|B\cap L|=|B\cap H|=2s-1.
$
By Proposition~\ref{prop:components-are-modules}, each such block is a module of $T$.
Let $k=2s-1$.
Then each block contains $k$ vertices in each of $L$ and $H$,
and hence contains $2k$ vertices in total.

Now choose a vertex $z$ from a third outdegree class.
Since $z$ lies outside these modules, it either beats every
vertex of each module or loses to every vertex of that module.
Therefore, the numbers of wins and losses of $z$ against
the vertices in $V_i$ must both be multiples of $k$.
By Proposition~\ref{prop:mp-outdegrees}, one of these two numbers is $h$
and the other is $h+1$, where $h$ is obtained by subtracting
$1$ from the size of each outdegree class and dividing
the result by $2$.
Since $k$ divides both numbers, it also divides their
difference $1$.
Hence $k=1$.
Thus the existence of a third outdegree class forces each
block formed from two consecutive outdegree classes
to contain exactly one vertex on each side.

Each vertex in $V_i$ has a unique partner in $V_{i+1}$
belonging to the same block, and vice versa.
Starting from each vertex in $V_0$ and successively
following its partners upwards, we obtain a column
$x_0,x_1,\ldots,x_{\ell-1}$ containing exactly one
vertex from each outdegree class.
Starting from any vertex and following its partners
backwards leads to a unique starting vertex in $V_0$.
Therefore, these columns are pairwise disjoint and
together cover all the vertices of $T$.

Since $k=1$, each pair of consecutive partners
$x_i\in V_i$ and $x_{i+1}\in V_{i+1}$ forms a block
$B=\{x_i,x_{i+1}\}$.
By Proposition~\ref{prop:components-are-modules}, $B$ is a module of $T$.
Moreover, since every two-vertex tournament is transitive,
each pair of consecutive partners forms a two-vertex
transitive module.
By Lemma~\ref{lem:transitive-module-union}, the union of two intersecting transitive
modules is again a transitive module.
Applying this result successively along each column
shows that the entire column is a transitive module.

Each column contains exactly one vertex of $V_0$.
By Proposition~\ref{prop:between-modules}, all arcs between any two disjoint
modules have the same direction.
Hence the quotient tournament is isomorphic to $T[V_0]$.
Lemma~\ref{lem:extension} gives an automorphism mapping any vertex
of $V_0$ to any other vertex of $V_0$.
Since this automorphism preserves outdegrees, it can
be restricted to $V_0$.
Therefore, the quotient tournament $R$ is vertex-transitive.

Moreover, by the preceding argument, each column is
a transitive module containing $\ell$ vertices, and its
induced tournament is isomorphic to $Tr_\ell$.
Consequently, $T\cong R[Tr_\ell]$.
\end{proof}

\begin{proposition}\label{prop:two-classes}
If a Kotzig tournament $T$ has exactly two outdegree classes, then
$T\cong R[P-w]$ for a vertex-transitive tournament $R$, an
arc-transitive tournament $P$ with at least three vertices, and
a vertex $w\in V(P)$.
\end{proposition}
\begin{proof}
In this case, the two outdegree classes together form the
whole tournament.
By Proposition~\ref{prop:blocks}, $V(T)$ is partitioned into several blocks.
By Proposition~\ref{prop:components-are-modules}, each block is a module of $T$.
Fix a block $B$ and let $K=T[B]$.
Then $L_B$ and $H_B$ each contain $k=2s-1$ vertices.
Take any two low-outdegree vertices from two blocks.
Lemma~\ref{lem:extension} gives an automorphism that maps the first vertex
to the second.
By Proposition~\ref{prop:blocks}, automorphisms permute the blocks.
Therefore, the tournaments induced by all the blocks are
isomorphic to $K$, the quotient tournament $R$ is
vertex-transitive, and $T\cong R[K]$.

Let $A$ and $M$ be two intersecting modules.
Suppose that $A\nsubseteq M$ and $M\nsubseteq A$.
Then we can choose
$
x\in A\setminus M,
y\in M\setminus A,
z\in A\cap M.
$
Without loss of generality, assume that $x\to y$;
otherwise, interchange the names of $A$ and $M$.
By the module property,
\[
\begin{aligned}
x\notin M,\ y\in M,\ x\to y
&\Longrightarrow M\subseteq N_T^+(x)
\Longrightarrow x\to z,\\
y\notin A,\ x\in A,\ x\to y
&\Longrightarrow A\subseteq N_T^-(y)
\Longrightarrow z\to y.
\end{aligned}
\]

Take any $t\in N_T^+(y)$.
Since $A\subseteq N_T^-(y)$, we have
$
N_T^+(y)\cap A=\varnothing,
$
and hence $t\notin A$.
We consider the following two cases.

If $t\in M$, then since $M\subseteq N_T^+(x)$, we have
$
t\in M\Longrightarrow x\to t.
$
If $t\notin M$, then $t\notin A\cup M$.
Since $y,z\in M$ and $x,z\in A$, applying the module
properties of $M$ and $A$ successively gives
$
y\to t
\overset{M}{\Longrightarrow} z\to t
\overset{A}{\Longrightarrow} x\to t.
$
Thus, for any $t\in N_T^+(y)$, we have
$t\in N_T^+(x)$.
Therefore,
$
N_T^+(y)\subseteq N_T^+(x).
$

Moreover, since $x\to y$, $x\to z$, and $z\to y$,
we have $y,z\in N_T^+(x)$ but $y,z\notin N_T^+(y)$.
Hence
$
N_T^+(y)\cup\{y,z\}\subseteq N_T^+(x),
$
which implies
$
d_T^+(x)\geq d_T^+(y)+2.
$
However, $T$ has exactly two consecutive outdegree classes,
so the difference between the outdegrees of any two
vertices is at most $1$, a contradiction.
Hence $A\nsubseteq M$ and $M\nsubseteq A$ cannot hold
simultaneously.
Therefore, $A\subseteq M$ or $M\subseteq A$, that is,
one of any two intersecting modules must be contained
in the other.

Take any $u\in B$ and switch at $u$ to obtain $T'$.
Since $C_u$ is entirely contained in the block, all the
modified arcs also lie within the block.
Thus $B$ remains a module in $T'$.
Choose any vertex $v$ in the original block $B$ that
belongs to a different original outdegree class from $u$.
Lemma~\ref{lem:root-attachments} gives an isomorphism $\phi\colon T'\to T$
that maps $u$, whose outdegree class has changed,
to $v$ in the original tournament.

Therefore, $\phi(B)$ and the original block $B$ are two
modules of the same size, both containing $v$.
By the containment relation established above, they
must be equal.
Hence
$
T'[B]\cong T[B]=K.
$
Thus the tournament induced by the block after switching
is still isomorphic to $K$.
By Lemma~\ref{lem:switch-sets} and the equality
$
N_T^+(x)\cap H_B=H_B\setminus C_x
$
obtained in the proof of Proposition~\ref{prop:components-are-modules}, for any
$x\in B$, we obtain
\[
\begin{aligned}
|N_T^+(x)\cap L_B|
&=|C_x\cap L_B|-\ind{x\in L_B}=s-\ind{x\in L_B},\\
|N_T^+(x)\cap H_B|
&=|H_B|-|C_x\cap H_B|=k-s=s-1.
\end{aligned}
\]

Therefore, since $k=2s-1$, we obtain
\[
\begin{aligned}
d_K^+(x)
&=|N_T^+(x)\cap L_B|
  +|N_T^+(x)\cap H_B|=2s-1-\ind{x\in L_B}\\
&=k-\ind{x\in L_B}=
\begin{cases}
k-1,&x\in L_B,\\
k,&x\in H_B.
\end{cases}
\end{aligned}
\]

Add a new vertex $w$ to $K$ and orient the arcs as follows:
$
x\to w\quad(x\in L_B),
w\to x\quad(x\in H_B).
$
Let $P$ be the resulting tournament.
Then
$
V(P)=B\cup\{w\}, P-w=K.
$

For any $x\in B$, we have
$
d_P^+(x)=d_K^+(x)+\ind{x\in L_B}=k-\ind{x\in L_B}+\ind{x\in L_B}=k.
$
Moreover,
$
d_P^+(w)=|H_B|=k.
$
Therefore, $P$ is a regular tournament on
$2k+1=4s-1$ vertices, with every vertex having
outdegree $k$, and $P-w=K$.
We now compare two tournaments.
One is $P-u$, and the other is $T'[B]$, where $T'$ is obtained by switching at $u$ in $T$.
Map $w$ in the former tournament to the root $u$
in the latter, and map the other surviving vertices
to themselves.
The arcs between the surviving vertices are clearly
identical, so it remains only to check the arcs incident
with $w$ and $u$.
In $P-u$, the vertex $w$ loses to every remaining
original low-outdegree vertex and beats every remaining
original high-outdegree vertex.

In $T'[B]$, by Proposition~\ref{prop:components-are-modules}, switching at $u$ reverses
precisely all the arcs directed from $u$ to the original
low-outdegree vertices and all the arcs directed from
the original high-outdegree vertices to $u$.
Therefore, in $T'[B]$, the vertex $u$ loses to every
other original low-outdegree vertex and beats every
other original high-outdegree vertex.
Hence $P-u\cong T'[B]\cong K=P-w.$ Thus deleting any original vertex $u$ gives a tournament
isomorphic to $K$. We know that for every $x\in V(P)$, we have $P-x\cong K$.
Deleting one more vertex gives a card of $K$.

If $u,v\in B$ have different original outdegrees,
then by the above isomorphism $\phi$, which satisfies
$\phi(u)=v$ and $\phi(B)=B$, we obtain
$
K-u=T'[B]-u\cong T[B]-v=K-v.
$
If $u$ and $v$ have the same original outdegree, choose
any vertex $z\in B$ whose original outdegree is different
from theirs.
By the above conclusion, we have
$
K-u\cong K-z\cong K-v.
$
Therefore, $K$ is a Kotzig tournament.
Since $K$ is a Kotzig tournament, all two-vertex
deletions of $P$ are isomorphic.

Since $P$ is regular and has order $4s-1\geq 3$,
it is non-transitive.
If $P$ has three vertices, then $P$ is a directed
$3$-cycle, and any two of its arcs can be mapped onto
each other by a cyclic permutation automorphism.
Hence $P$ is arc-transitive.
In the remaining cases, by Lemma~\ref{lem:jean-pouzet}, $P$ is
arc-transitive.
Substituting into $T\cong R[K]$, we obtain
$T\cong R[P-w]$.
\end{proof}

\begin{proof}[Proof of Theorem~\ref{thm:main}]
Necessity. Let $T$ be a nonempty finite Kotzig tournament.
If $T$ has only one outdegree class, then by Lemma~\ref{lem:extension},
$T$ is vertex-transitive.
Taking $R=T$ and $\ell=1$, we obtain $T\cong R[Tr_1]$.
If $T$ has exactly two outdegree classes, then by
Proposition~\ref{prop:two-classes}, we have $T\cong R[P-w]$. If $T$ has at least three outdegree classes, then by
Proposition~\ref{prop:at-least-three-classes}, we have $T\cong R[Tr_\ell]$.
The above three cases cover all nonempty finite Kotzig
tournaments. This completes the proof of necessity.

Sufficiency. Deleting any vertex from the transitive
tournament $\mathrm{Tr}_{\ell}$ gives a transitive
tournament with one fewer vertex.
If $\ell=1$, the unique card is empty.
Therefore, $\mathrm{Tr}_{\ell}$ is a Kotzig tournament.
In an arc-transitive tournament $P$, any two distinct
vertices determine an arc, and any two arcs can be
mapped onto each other by an automorphism.
Therefore, all two-vertex deletions of $P$ are isomorphic,
and hence $P-w$ is a Kotzig tournament.
By Lemma~\ref{lem:kotzig-product}, if $R$ is vertex-transitive and $K$ is a
Kotzig tournament, then $R[K]$ is a Kotzig tournament.
Substituting the above two tournaments for $K$, respectively,
completes the proof of sufficiency.
\end{proof}

\Needspace{11\baselineskip}
\begin{samepage}
\medskip
\noindent\textbf{Acknowledgment.} Yulai Ma and Jiaxiang Yang were supported by the National Natural Science Foundation of China (Nos.~12631013, 12601673).

\noindent\textbf{Declaration of AI Assistance.}
During the preparation of this manuscript, the authors used ChatGPT to assist in exploring proof strategies, checking technical details, and improving the language and readability of the manuscript. The authors independently checked all mathematical arguments and results, and take full responsibility for the content of the article.



\end{samepage}

\end{document}